\documentclass[11pt,a4paper]{article}
\usepackage[T1]{fontenc}
\usepackage{lmodern}
\usepackage[width=150mm,top=26mm,bottom=29mm,footskip=14mm]{geometry}
\usepackage{amsmath,amssymb,amsthm}
\usepackage{graphicx,booktabs,microtype,placeins}
\usepackage[font=small,labelfont=bf]{caption}
\usepackage[numbers,sort&compress]{natbib}
\usepackage{xcolor}
\definecolor{linkblue}{RGB}{18,65,105}
\usepackage[colorlinks=true,allcolors=linkblue,bookmarksnumbered]{hyperref}
\hypersetup{pdftitle={Explicit Stopping Rules in a Finite-Horizon Controller-Stopper Game},
            pdfauthor={Lihua Bai and Linyu Miao},
            pdfkeywords={Controller-stopper game, optimal stopping, stochastic control, free boundary, Legendre transform}}
\newtheorem{theorem}{Theorem}[section]
\newtheorem{proposition}[theorem]{Proposition}
\newtheorem{lemma}[theorem]{Lemma}
\newcommand{\dd}{\mathrm{d}}
\newcommand{\ee}{\mathrm{e}}
\newcommand{\R}{\mathbb R}
\newcommand{\E}{\mathbb E}
\newcommand{\Vd}{\widetilde V}
\providecommand{\doi}[1]{\url{https://doi.org/#1}}
\title{\bfseries\LARGE Explicit Stopping Rules in a\\[2pt]
  Finite-Horizon Controller--Stopper Game}
\author{Lihua Bai\qquad Linyu Miao\thanks{Corresponding author: Linyu Miao.}\\[6pt]
  \small Department of Mathematical Sciences, Nankai University, Tianjin, China\\
  \small\href{mailto:lhbai@nankai.edu.cn}{lhbai@nankai.edu.cn}\quad
  \href{mailto:mly202210@126.com}{mly202210@126.com}}
\date{}

\begin{document}
\raggedbottom
\maketitle
\vspace{-1.5em}

\begin{abstract}
We study a finite-horizon zero-sum game in which a controller influences
both the drift and the volatility of a diffusion to maximize the expected
discounted payoff, while a stopper chooses when to end the game to
minimize it. The payoff is concave and piecewise linear with one kink.
A Legendre transform leads to a linear parabolic problem on the fixed
interval between the two slopes of the payoff. We solve this problem by
a Fourier sine expansion or by reflection on a half-line. We then
reconstruct the value function and establish a saddle point by a direct
stochastic verification argument. This in turn delivers explicit expressions for the optimal stopping boundaries, together with an analytical characterization of the optimal control.
The optimal stopping rule may involve one or two time-dependent
boundaries, depending on the shape of the payoff. Comparative statics
and numerical examples illustrate how the boundaries vary with the
model parameters.


\end{abstract}

\section{Introduction}\label{sec:intro}

Optimal stopping is central to decisions about option exercise,
irreversible investment and project abandonment
\cite{DixitPindyck,PeskirShiryaev2006}. In each case the decision
maker compares the payoff from stopping now with the expected return
from waiting. In the classical formulation the dynamics of the state
process are given. When an opposing player controls the state, the
return from waiting also depends on the opponent's actions. The
stopping problem then becomes a controller--stopper game.

A basic question is whether the order in which the players commit
affects the outcome under optimal play. In a discrete-time game between
a gambler and a stopper, Maitra and Sudderth \cite{MaitraSudderth1996}
showed that the upper and lower value functions coincide. For a class
of one-dimensional diffusions, Karatzas and Sudderth \cite{KaratzasSudderth2001} recovered a saddle point by
solving an ordinary stopping problem for a suitably chosen diffusion.
A different approach, going back to Bensoussan and Friedman \cite{BensoussanFriedman1974}, is to characterize the
value function by a variational inequality. For finite-horizon games
with controlled drift and volatility, Bayraktar and Huang
\cite{BayraktarHuang} used a weak dynamic programming principle
to identify the value function as the viscosity solution of an
obstacle problem. Related formulations range from robust stopping to
games with controlled jumps or transition rates
\cite{BayraktarYao,BayraktarLi2019,PalSaha2020}.

Once the value function has been characterized, a further question is
where it meets the payoff. For a time-homogeneous diffusion in one
dimension, locating the stopping region over an infinite horizon can
reduce to finding a few constant thresholds. Examples include
games with singular controls \cite{HernandezHernandezSimonZervos2015}
and nonzero-sum games with impulse controls \cite{CampiDeSantis2020}.
With a finite horizon the thresholds can move as maturity approaches.
For games with singular controls, Bovo, De Angelis and coauthors
characterized the optimal stopping time in terms of the value function
\cite{BovoDeAngelisIssoglio2024,BovoDeAngelis2026HalfLine,BovoDeAngelisPalczewski2024,BovoDeAngelisPalczewski2025}.
In one dimension, Bovo and De Angelis \cite{BovoDeAngelis2025Saddle}
went on to construct a saddle point in terms of two moving boundaries,
one for stopping and the other for control.

In finite-horizon optimal stopping problems, the free boundary can be
difficult to determine explicitly even when the state process is
uncontrolled. The classical American put illustrates this difficulty.
For a perpetual put, the holder exercises when the stock price falls
below a fixed level
\cite{PeskirShiryaev2006}. Once a maturity date is imposed,
the exercise boundary becomes the unknown function in a nonlinear
integral equation \cite{PeskirAmerican2005}. A
controller--stopper game adds a further difficulty: the control
determines the dynamics up to the stopping boundary, while the
location of that boundary affects the choice of control. Explicit
solutions for both players over a finite horizon remain scarce.

In this paper we derive explicit stopping boundaries for a class of
finite-horizon zero-sum games in which a single unbounded control enters
both the drift and the volatility of a diffusion. The controller maximizes
the expected discounted payoff and the stopper minimizes it. The payoff
is concave and piecewise linear, with a single kink at $m$. We call
$m$ the benchmark: the payoff increases at unit rate up to $m$, and
above $m$ it may increase at a lower rate, remain constant or decrease.
In the last case the stopper may
wish to stop at high as well as low states: waiting gives the controller
a chance to move the state back toward the benchmark and increase
the payment.

A natural way to exploit the two slopes of the payoff is to use convex
duality. Bayraktar and Young \cite{BayraktarYoung2011} used a related
payoff in their dual formulation of a lifetime ruin problem. Their
controller--stopper game has an infinite horizon, a running reward and
a capped payoff at stopping. In finite-horizon investment problems where
a single investor chooses both the
portfolio and the stopping time, Jian et al.~\cite{JianLiYi2014} and
Guan et al.~\cite{GuanLiXuYi2017} used a dual transformation to linearize
the differential equation. In those problems the location of the free
boundary still has to be determined in the dual variables.

In our game the Legendre transform also fixes the domain of the
equation. To see why, consider a point where the value function meets
one of the two affine parts of the payoff. The location of the point
is unknown, but smooth fit prescribes the derivative there: it must
equal the slope of that part of the payoff. Subtracting the slope
times the state from the payoff leaves just the intercept. Thus the
two slopes fix the dual interval, and the intercepts give the boundary
values at its nonzero endpoints. We solve the resulting linear parabolic
equation by Fourier expansion or reflection. The negative spatial
derivative at each nonzero endpoint gives the corresponding stopping
boundary directly, with no further equation to solve.

The diffusion associated with the linear equation also yields a
single stopping time for all admissible controls. A martingale
argument shows that the resulting expected payoff
never exceeds the candidate value function at the initial state.
The controller, in turn, must allow for the possibility that the
stopper waits even after the state enters the stopping region. We
extend the feedback control to that region and prove the reverse
inequality for every stopping time. This direct verification establishes
a saddle point and identifies the value function.

The formulas reveal a distinction between stopping the game and
setting the control to zero. Under the parameter conditions stated in
Section~\ref{sec:model}, stopping can be optimal at both low and high
states even when the payoff is strictly increasing. Capping the payoff
eliminates the upper stopping boundary.
At sufficiently high states the controller then sets the control to
zero and the stopper waits until maturity. We establish how the
boundaries vary with the slope above the benchmark. In our numerical
examples, increasing the autonomous drift rate lowers the upper boundary
when the payoff is increasing above the benchmark and raises it when
the payoff is decreasing there.

Section~\ref{sec:model} formulates the game and identifies cases of
immediate stopping. Section~\ref{sec:dual} solves the dual problem and
studies the boundary curves. Section~\ref{sec:reconstruction} constructs
and verifies the saddle point. Section~\ref{sec:numerics} presents the
numerical results, and Section~\ref{sec:conclusions} concludes.

\section{Model Formulation}\label{sec:model}

\subsection{Controls and Stopping Strategies}

Let $(\Omega,\mathcal F,(\mathcal F_s)_{s\ge0},\mathbb P)$ satisfy the usual
conditions and support a standard Brownian motion $W$. Fix $T>0$ and
$(t,x)\in[0,T]\times\R$. For a control $\pi$, let $X^\pi$ solve
\begin{equation}\label{eq:state}
 \dd X_s=(\beta X_s+\mu\pi_s)\,\dd s+\sigma\pi_s\,\dd W_s,
 \qquad X_t=x,\quad t\le s\le T,
\end{equation}
where $\beta\in\R$ and $\mu,\sigma\ne0$. The set $\mathcal A_t$ consists
of all progressively measurable real-valued controls such that
$\E\int_t^T\pi_s^2\,\dd s<\infty$. For each such process the linear
equation \eqref{eq:state} has a unique strong solution. Applying the
maximal inequality to the stochastic integral in $\ee^{-\beta s}X^\pi_s$
gives
\begin{equation}\label{eq:state-moment}
 \E\sup_{t\le s\le T}|X_s^\pi|^2
 \le C\left(x^2+\E\int_t^T\pi_s^2\,\dd s\right),
\end{equation}
where $C$ depends only on the coefficients and $T$.

Let $\mathcal T_{t,T}$ be the set of stopping times with values in $[t,T]$.
The controller maximizes and the stopper minimizes
\begin{equation}\label{eq:Psi}
 J(t,x;\pi,\tau):=\E\bigl[\ee^{-\rho(\tau-t)}\Psi(X^\pi_\tau)\bigr],
 \qquad \Psi(x):=x-\kappa(x-m)^+,
\end{equation}
where $z^+=\max\{z,0\}$, $\rho>0$, $m\ge0$ and $\kappa>0$.
The slopes of $\Psi$ are $1$
and $1-\kappa$. A fall in the marginal payoff at $m$ can represent a
change in incentives at a reference level \cite{KahnemanTversky1979}.
For $\kappa=1$ the payment is capped at $m$, whereas for $\kappa>1$
a further increase in the state reduces the payment. The linear growth
of $\Psi$ and \eqref{eq:state-moment} ensure integrability.

If the controller commits to $\pi$ first, the stopper responds with a
stopping time. If the stopper commits first, the choice is a rule
$\gamma:\mathcal A_t\to\mathcal T_{t,T}$. We denote by $\Gamma_{t,T}$
the set of such rules satisfying the following nonanticipation condition.
For each $s\in[t,T]$, if $\pi^1=\pi^2$ almost everywhere on $[t,s]\times
\Omega$ with respect to $\dd r\otimes\dd\mathbb P$, then
\[
 \mathbf1_{\{\gamma[\pi^1]\le s\}}
 =\mathbf1_{\{\gamma[\pi^2]\le s\}}\quad\text{almost surely}.
\]
Thus the rule may depend on past controls. The two orders of commitment
give the lower and upper value functions, respectively,
\begin{align}
 U^-(t,x)&:=\sup_{\pi\in\mathcal A_t}\inf_{\tau\in\mathcal T_{t,T}}
                 J(t,x;\pi,\tau),\label{eq:Vlower}\\
 U^+(t,x)&:=\inf_{\gamma\in\Gamma_{t,T}}\sup_{\pi\in\mathcal A_t}
                 J(t,x;\pi,\gamma[\pi]).\label{eq:U}
\end{align}
For each $\pi$ and $\gamma$, the inner infimum in \eqref{eq:Vlower}
is at most $J(t,x;\pi,\gamma[\pi])$. Hence $U^-\le U^+$.
Immediate stopping gives $U^+\le\Psi$, and the zero control supplies a
finite lower bound. We write $V$ for the common value function when
$U^-=U^+$.

\subsection{Immediate Stopping}

\begin{proposition}\label{prop:trivial-regime}
Immediate stopping is optimal and $U^+=U^-=\Psi$ if either $m=0$, or
$m>0$, $0<\kappa<1$ and $\rho\le\beta(1-\kappa)$.
\end{proposition}
\begin{proof}
Use the feedback control $\pi_s^0=(\rho-\beta)(X_s-m)/\mu$. With
$\nu=\sigma(\rho-\beta)/\mu$, the closed-loop equation becomes
\[
 \dd X_s=\bigl[\rho(X_s-m)+\beta m\bigr]\dd s
          +\nu(X_s-m)\,\dd W_s.
\]
The coefficients are Lipschitz with linear growth, so $\pi^0\in\mathcal A_t$.
If $m=0$, the state preserves its sign and
\[
 \ee^{-\rho(s-t)}\Psi(X_s)
 =\Psi(x)\exp\bigl(\nu(W_s-W_t)-\tfrac12\nu^2(s-t)\bigr)
\]
is a true martingale.

In the second case, the diffusion coefficient vanishes at $m$.
Indeed, $\dd\langle X\rangle_s=\nu^2(X_s-m)^2\dd s$, so the right local
time at $m$ has zero increment on $[t,T]$ by the occupation density formula:
\[
 0\le\frac1\varepsilon\int_t^T
 \mathbf1_{\{m\le X_s<m+\varepsilon\}}\,\dd\langle X\rangle_s
 \le\nu^2(T-t)\varepsilon\longrightarrow0.
\]
Applying Tanaka's formula to $(X_s-m)^+$ gives
\[
 \begin{aligned}
 \dd\bigl(\ee^{-\rho(s-t)}\Psi(X_s)\bigr)
 &=m\ee^{-\rho(s-t)}
   \bigl[\beta-\rho-\beta\kappa\mathbf1_{\{X_s>m\}}\bigr]\dd s\\
 &\quad+\ee^{-\rho(s-t)}
 (1-\kappa\mathbf1_{\{X_s>m\}})\sigma\pi_s^0\,\dd W_s .
 \end{aligned}
\]
The drift is nonnegative since $\rho\le\beta(1-\kappa)$, and the
stochastic integral is a martingale by admissibility. In either case
optional sampling yields $J(t,x;\pi^0,\tau)\ge\Psi(x)$ for every $\tau$.
The bounds $U^-\le U^+\le\Psi$ give the claim.
\end{proof}

\noindent\textbf{Assumption 1.} \emph{For the rest of the paper,
$m>0$ and $\rho>\beta\ge0$.}

\smallskip
We use $\rho>\beta$ to locate the curves defined by the endpoint slopes
relative to $m$,
and $\beta\ge0$ in estimating the curvature at a negative dual endpoint.
Set $\delta:=\rho-\beta$ and $\theta:=|\mu/\sigma|$.

\subsection{The Equation for the Candidate Value Function}

For a constant control $p\in\R$, define the discounted generator
\begin{equation}\label{eq:controlled-generator}
 \mathfrak D^p f:= f_t+\tfrac12\sigma^2p^2 f_{xx}
                     +(\beta x+\mu p)f_x-\rho f.
\end{equation}
The formal variational inequality for the game is
\begin{equation}\label{eq:HJBI}
 \min\left\{\sup_{p\in\R}\mathfrak D^p V,\ \Psi-V\right\}=0,
 \qquad V(T,x)=\Psi(x).
\end{equation}
The comparison result of Bayraktar and Huang \cite{BayraktarHuang}
does not apply directly. The coefficients in \eqref{eq:state} grow
with the control, contrary to the uniform growth bound in
\cite[(2.3)]{BayraktarHuang}. Their control problem also requires a
nonnegative stopping payoff, whereas $\Psi(x)=x<0$ for $x<0$.
Moreover,
$\sup_p\mathfrak D^p f=+\infty$ if $f_{xx}>0$, or if $f_{xx}=0$ and
$f_x\ne0$. We use \eqref{eq:HJBI} to construct a candidate and prove
the two game bounds in Section~\ref{sec:reconstruction}.

At points where $V<\Psi$ and $V_{xx}<0$, maximizing the quadratic in $p$
gives $p=-\mu V_x/(\sigma^2 V_{xx})$ and
\begin{equation}\label{eq:nonlinear}
 V_t+\beta xV_x-\frac{\theta^2}{2}\frac{V_x^2}{V_{xx}}-\rho V=0.
\end{equation}
The unknown region on which this equation holds is determined below
from a linear equation in the variable $y=V_x$.

\section{The Auxiliary Linear Problem}\label{sec:dual}

For a smooth concave function $v$, consider the Legendre transform
$\widetilde v(t,y)=\sup_x\{v(t,x)-xy\}$; see, e.g., \cite{Pham}.
At an interior maximizer with $v_{xx}<0$ we have
\[
 y=v_x,\qquad x=-\widetilde v_y,\qquad
 v_t=\widetilde v_t,\qquad v_{xx}=-1/\widetilde v_{yy}.
\]
The transform of $\Psi$ equals $m(1-y)$ for $1-\kappa\le y\le1$
and is infinite otherwise. At a point of smooth contact with $\Psi$
away from $m$, the derivative $v_x$ must equal either $1$ or $1-\kappa$.
This suggests solving the equation obtained from \eqref{eq:nonlinear},
\begin{equation}\label{eq:aux-pde}
 \Vd_t+\tfrac12\theta^2y^2\Vd_{yy}+\delta y\Vd_y-\rho\Vd=0
\end{equation}
for $t<T$, $1-\kappa<y<1$ and $y\ne0$, with
\begin{equation}\label{eq:aux-terminal}
 \begin{aligned}
 \Vd(T,y)&=m(1-y), &&1-\kappa\le y\le1,\\
 \Vd(t,1)&=0, &&\kappa>0,\\
 \Vd(t,1-\kappa)&=m\kappa, &&\kappa\ne1.
 \end{aligned}
\end{equation}
At each nonzero endpoint the prescribed value is the intercept of the
corresponding affine part of $\Psi$. For $\kappa\ge1$, zero lies at
infinity in logarithmic coordinates: $\log|y|\to-\infty$ as $y\to0$.
We therefore impose no boundary condition at zero. We seek a bounded continuous solution, classical on each open
interval of nonzero slopes. Derivatives at the endpoints of
$[1-\kappa,1]$ are taken from within the interval.

\subsection{Explicit Formulas}\label{subsec:formulas}

In this section write $\tau=T-t$ for time to maturity and put
$c:=\delta/\theta^2-1/2$. We use the standard Fourier and reflection
formulas for the heat equation \cite{Evans2010}. In logarithmic
coordinates the difference of two bounded solutions solves a homogeneous
constant-coefficient equation with zero initial and lateral data.
The maximum principle gives uniqueness on a bounded interval. On a
half-line one can equivalently stop the associated Brownian motion with
constant drift at zero, at level $R$, or at time $\tau$. For each fixed
starting point the probability of reaching $R$ by $T$ tends to zero.
This proves uniqueness there as well.

\begin{proposition}\label{prop:aux-series}
Suppose $0<\kappa<1$. Put $L=-\log(1-\kappa)$ and $\lambda_n=n\pi/L$.
Then
\begin{equation}\label{eq:aux-series}
 \Vd(t,y)=m(1-y)-y^{-c}\sum_{n=1}^\infty B_n(t)
                 \sin\bigl(\lambda_n(\log y+L)\bigr),
\end{equation}
where
\[
 \beta_n=\rho+\tfrac12\theta^2(c^2+\lambda_n^2),\qquad
 B_n(t)=\frac{q_n}{\beta_n}(1-\ee^{-\beta_n\tau}),
\]
\begin{equation}\label{eq:qn}
 q_n=\frac{2m\lambda_n}{L}
 \left[\rho\frac{\ee^{-cL}-(-1)^n}{c^2+\lambda_n^2}
       -\beta\frac{\ee^{-(1+c)L}-(-1)^n}{(1+c)^2+\lambda_n^2}\right].
\end{equation}
\end{proposition}
\begin{proof}
Set $z=\log y$ and $w(\tau,z)=y^c[m(1-y)-\Vd(T-\tau,y)]$.
On $(-L,0)$ the function $w$ has zero initial and boundary data and
satisfies
\[
 w_\tau=\tfrac12\theta^2w_{zz}-(\rho+\tfrac12\theta^2c^2)w+q(z),
 \qquad q(z)=m\ee^{cz}(\rho-\beta\ee^z).
\]
For any real $p$, direct integration gives
\[
 \int_{-L}^0\ee^{pz}\sin\bigl(\lambda_n(z+L)\bigr)\,\dd z
 =\lambda_n\frac{\ee^{-pL}-(-1)^n}{p^2+\lambda_n^2}.
\]
Taking $p=c$ and $p=c+1$ gives the sine coefficients \eqref{eq:qn}
of $q$. The $n$th coefficient of $w$ therefore equals
\[
 \int_0^\tau\ee^{-\beta_n(\tau-s)}q_n\,\dd s
 =\frac{q_n}{\beta_n}(1-\ee^{-\beta_n\tau})=B_n(t).
\]
This proves \eqref{eq:aux-series}. Since $q_n=O(n^{-1})$ and
$B_n(t)=O(n^{-3})$ uniformly in $t$, the series and its first spatial derivative converge
absolutely and uniformly up to the endpoints. Interior smoothness follows
from the heat equation.

To evaluate $-w_{zz}$ in Section~\ref{sec:numerics}, note that for fixed
$t<T$, \eqref{eq:qn} gives
\[
 \lambda_n^2B_n(t)=
 \frac{4\bigl[q(-L)-(-1)^nq(0)\bigr]}{\theta^2 L\lambda_n}
 +O(n^{-3}).
\]
On $(-L,0)$ the sine series of the leading terms sums to
$2[(z+L)q(0)-zq(-L)]/(\theta^2L)$, the linear interpolant of
$2q/\theta^2$ at the endpoints. The remainder converges absolutely
and uniformly.
\end{proof}

\begin{proposition}\label{prop:half-line}
Suppose $\kappa\ge1$. Write $y=a\ee^{-r}$, $r\ge0$, with $a=1$ for
$y>0$ and $a=1-\kappa$ for $y<0$ (the latter only if $\kappa>1$).
Put $h=\theta\sqrt{\tau}$,
$\lambda=c-\sqrt{c^2+2\rho/\theta^2}$ and let $\Phi$ be the standard
normal distribution function. For $\tau>0$ define
\begin{align*}
 F_j(\tau,r)&=\ee^{-jr}\Phi\bigl(r/h-(c+j)h\bigr)
       -\ee^{(2c+j)r}\Phi\bigl(-r/h-(c+j)h\bigr),\quad j=0,1,\\
 G(\tau,r)&=\ee^{\lambda r}\Phi\bigl(-r/h+(c-\lambda)h\bigr)
       +\ee^{(2c-\lambda)r}\Phi\bigl(-r/h-(c-\lambda)h\bigr).
\end{align*}
Then $\Vd(t,0)=m\ee^{-\rho\tau}$ and
\begin{equation}\label{eq:halfline}
 \Vd(t,a\ee^{-r})=m\bigl[\ee^{-\rho\tau}F_0(\tau,r)
            -a\ee^{-\beta\tau}F_1(\tau,r)+(1-a)G(\tau,r)\bigr].
\end{equation}
For $y>0$ the solution is independent of $\kappa\ge1$.
\end{proposition}

\begin{proof}
For $u(\tau,r)=\Vd(T-\tau,a\ee^{-r})$, the transformed equation is
\begin{equation}\label{eq:log-pde}
 u_\tau=\tfrac12\theta^2u_{rr}-c\theta^2u_r-\rho u,\qquad
 u(\tau,0)=m(1-a),\qquad u(0,r)=m(1-a\ee^{-r}).
\end{equation}
Since $\tfrac12\theta^2\lambda^2-c\theta^2\lambda-\rho=0$, writing
\[
 u(\tau,r)=m(1-a)\ee^{\lambda r}
   +\ee^{cr-(\rho+c^2\theta^2/2)\tau}g(\tau,r)
\]
gives $g_\tau=\tfrac12\theta^2g_{rr}$ with zero boundary data and
\[
 g(0,r)=m\ee^{-cr}\bigl[1-a\ee^{-r}-(1-a)\ee^{\lambda r}\bigr].
\]
The reflected heat kernel is the same as for an absorbing barrier in
option pricing \cite{Linetsky}. If $\phi=\Phi'$, completing the square gives
\[
 \begin{aligned}
 &\int_0^\infty\!\biggl[\phi\biggl(\frac{r-z}{h}\biggr)
             -\phi\biggl(\frac{r+z}{h}\biggr)\biggr]
             \ee^{p z}\,\frac{\dd z}{h}
 \\
 &\qquad=\ee^{p^2h^2/2}
 \bigl[\ee^{pr}\Phi(r/h+ph)-\ee^{-pr}\Phi(-r/h+ph)\bigr].
 \end{aligned}
\]
Applying the identity with $p=-c,-c-1,\lambda-c$ yields
\eqref{eq:halfline}. The limit as $r\to\infty$ gives the stated value
at zero, with uniformity established below.
\end{proof}

\subsection{Monotonicity and Strict Convexity}\label{subsec:aux-mon-conv}

The reconstruction requires strict convexity of $\Vd(t,\cdot)$, while
admissibility of the control requires a uniform bound on
$K(t,y):=y\Vd_{yy}(t,y)$. We first record the behavior at zero.

\begin{lemma}\label{lem:natural-boundary}
For $\kappa\ge1$, as $y\to0$ within $[1-\kappa,1]$,
uniformly for $0\le\tau\le T$,
\begin{equation}\label{eq:at-zero}
 \bigl(\Vd,\Vd_y,\Vd_{yy}\bigr)(T-\tau,y)
 \longrightarrow (m\ee^{-\rho\tau},-m\ee^{-\beta\tau},0)
 .
\end{equation}
\end{lemma}
\begin{proof}
For $y=a\ee^{-r}$, separate the affine terms in \eqref{eq:halfline}:
\[
 u(\tau,r)=m\ee^{-\rho\tau}-my\ee^{-\beta\tau}+R(\tau,r).
\]
Using $1-\Phi(z)=\Phi(-z)$, we see that the Gaussian terms in $R$
have arguments of the form $-r/h+ph$ for finitely many constants $p$.
For large $r$ these arguments are at most $-r/(2h)$ uniformly in $\tau$.
The bound $\Phi(-z)\le\phi(z)/z$ for $z>0$ and differentiation give, for $0<\tau\le T$,
\[
 \sum_{j=0}^{2}|\partial_r^jR(\tau,r)|
 \le C\ee^{Cr}(1+r^3)(1+h^{-3})\ee^{-r^2/(8h^2)}
 \le C\ee^{Cr-r^2/(16\theta^2T)},
\]
where the last inequality uses the boundedness of
$z^3\ee^{-z^2/16}$ for $z=r/h\ge0$ and $h\le\theta\sqrt T$.
At $\tau=0$ the remainder vanishes. Since $\dd r/\dd y=-1/y$ on both
sides of zero,
\[
 \Vd_y(T-\tau,y)=-m\ee^{-\beta\tau}-\frac{R_r}{y},\qquad
 \Vd_{yy}(T-\tau,y)=\frac{R_{rr}+R_r}{y^2}.
\]
The Gaussian bound dominates $|y|^{-2}=\ee^{2r}/a^2$ uniformly in
$\tau$, which gives \eqref{eq:at-zero}.
\end{proof}

\begin{proposition}\label{prop:aux-mon-conv}
For each $t<T$, $\Vd_y(t,y)<0$ for $1-\kappa\le y\le1$ and
$\Vd_{yy}(t,y)>0$ for every nonzero $y$ in this interval.
Thus $y\mapsto-\Vd_y(t,y)$ is continuous and strictly decreasing on
$[1-\kappa,1]$. With $K(t,0)=0$ when $\kappa\ge1$,
\begin{equation}\label{eq:dual-curvature-bound}
 \sup_{0\le t<T,\ 1-\kappa\le y\le1}
       \bigl(|\Vd_y(t,y)|+|K(t,y)|\bigr)<\infty .
\end{equation}
\end{proposition}
\begin{proof}
We first justify the bounds near maturity, where the terminal and lateral
data need not give the same second derivative at a corner. Write
$H(\tau,y)=m(1-y)-\Vd(T-\tau,y)$. By \eqref{eq:aux-terminal}, $H$
vanishes at $\tau=0$ and at each nonzero endpoint of $[1-\kappa,1]$.
For $1-\kappa<y<1$ and $y\ne0$,
\begin{equation}\label{eq:deficit}
 H_\tau=\tfrac12\theta^2y^2H_{yy}+\delta yH_y-\rho H
          +m(\rho-\beta y).
\end{equation}
Let $S_s$ be the transition semigroup of the geometric diffusion with
drift $\delta y$ and diffusion coefficient $\theta y$, discounted at rate
$\rho$ and killed upon reaching a nonzero endpoint of $[1-\kappa,1]$.
Duhamel's formula in logarithmic coordinates gives, for $f(y)=m(\rho-\beta y)$,
\[
 H(\tau,\cdot)=\int_0^\tau S_s f\,\dd s,\qquad
 0<H_\tau=S_\tau f\le\|f\|_\infty
\]
in the interior, since $f>0$. In particular $0\le H\le\tau\|f\|_\infty$.
On each closed subinterval separated from zero, including a nonzero
endpoint, \eqref{eq:deficit} bounds
$\partial_y(|y|^{2\delta/\theta^2}H_y)$ uniformly. Indeed,
\[
 \partial_y\bigl(|y|^{2\delta/\theta^2}H_y\bigr)
 =\frac{2|y|^{2\delta/\theta^2}}{\theta^2y^2}
       (H_\tau+\rho H-f).
\]
The mean value theorem bounds $H_y$ at one point of the subinterval.
Integration of the last identity bounds $H_y$ throughout it, and
\eqref{eq:deficit} then bounds $H_{yy}$.
For small $\tau>0$, take a step of length $\sqrt{\tau}$ in whichever
direction stays in the subinterval. Taylor's formula gives
\[
 |H_y(\tau,y)|\le
 \frac{2\|H(\tau,\cdot)\|_\infty}{\sqrt{\tau}}
 +\frac{\sqrt{\tau}}2\|H_{yy}(\tau,\cdot)\|_\infty
 \le C\sqrt{\tau},
\]
where both norms are taken on the subinterval.
Together with Lemma~\ref{lem:natural-boundary} these estimates give
\eqref{eq:dual-curvature-bound} and $\Vd_y(T-,y)=-m$.
At each interior nonzero $y$, $S_\tau f\to f$ locally uniformly by continuity of the paths and of $f$.
Thus \eqref{eq:deficit} yields $K(T-,y)=0$ locally uniformly away from
zero and the two endpoints.

Differentiation of \eqref{eq:aux-pde} shows that
\begin{equation}\label{eq:pde-WK}
 w_t+\tfrac12\theta^2y^2w_{yy}+(\delta+\theta^2)yw_y-\beta w=0,
 \qquad w\in\{\Vd_y,K\}.
\end{equation}
For $t<T$ both functions are smooth up to each nonzero endpoint by
parabolic boundary regularity in logarithmic coordinates.
Comparison with $0$ and $m\kappa$ gives $0<\Vd<m\kappa$ in the interior.
Hopf's lemma yields $\Vd_y(t,a)<0$ at each nonzero endpoint $a$.
The terminal value $-m$ and \eqref{eq:at-zero} now imply $\Vd_y<0$
by the maximum principle.

At each nonzero endpoint $a$ of $[1-\kappa,1]$ the boundary value is
constant in time, so
\begin{equation}\label{eq:endpoint}
 \tfrac12\theta^2 a^2\Vd_{yy}(t,a)
      =\rho m(1-a)-\delta a\Vd_y(t,a).
\end{equation}
The right-hand side is positive for $a>0$. For $a=1-\kappa<0$, the
negative root $\lambda$ in Proposition~\ref{prop:half-line} satisfies
$-\rho/\delta\le\lambda\le-1$. Indeed, the polynomial
$P(z)=\theta^2z^2/2-c\theta^2z-\rho$ satisfies
$P(-1)=-\beta$ and $P(-\rho/\delta)=\theta^2\rho\beta/(2\delta^2)$.
Consequently
\[
 1-a\ee^{-r}-(1-a)\ee^{\lambda r}\ge 1-\ee^{-r}>0,\qquad r>0.
\]
Thus $g(0,r)>0$ for $r>0$ in the proof of
Proposition~\ref{prop:half-line}. Positivity of the reflected heat
kernel and Hopf's lemma give $g_r(\tau,0)>0$ for $\tau>0$.
Differentiating the representation of $u$ at $r=0$ and using
$g(\tau,0)=0$, we obtain
\[
 \begin{aligned}
 -a\Vd_y(t,a)=u_r(\tau,0)
 &=m(1-a)\lambda+\ee^{-(\rho+c^2\theta^2/2)\tau}g_r(\tau,0)\\
 &>m(1-a)\lambda\ge-\rho m(1-a)/\delta .
 \end{aligned}
\]
Consequently \eqref{eq:endpoint} yields
\[
 \tfrac12\theta^2a^2\Vd_{yy}(t,a)
 =\rho m(1-a)+\delta u_r(\tau,0)>0.
\]

It follows that $K(t,a)$ has the sign of $a$ at each nonzero endpoint.
To handle the corners at maturity in \eqref{eq:pde-WK}, let $Z$ solve
\[
 \dd Z_s=(\delta+\theta^2)Z_s\,\dd s+\theta Z_s\,\dd W_s,\qquad
 Z_t=y\in(1-\kappa,1)\setminus\{0\}.
\]
Write $\zeta$ for the first time $Z$ reaches $1$ or $1-\kappa$.
Since $Z$ preserves its sign, any endpoint it reaches is nonzero.
Applying It\^o's formula up to $\zeta\wedge(T-\varepsilon)$
and using the boundedness of $K$ gives
\[
 \begin{aligned}
 K(t,y)
 &=\E_{t,y}\bigl[\ee^{-\beta(\zeta-t)}K(\zeta,Z_\zeta)
                    \mathbf1_{\{\zeta\le T-\varepsilon\}}\bigr]\\
 &\quad+\E_{t,y}\bigl[\ee^{-\beta(T-\varepsilon-t)}
  K(T-\varepsilon,Z_{T-\varepsilon})
                    \mathbf1_{\{\zeta>T-\varepsilon\}}\bigr].
 \end{aligned}
\]
The second term tends to zero by bounded convergence. Indeed, $Z$
never reaches zero, $\mathbb P_{t,y}(\zeta=T)=0$ since $Z_T$ has no
atoms, and on $\{\zeta>T\}$ the local uniform limit of $K$ at maturity
applies near $Z_T$. Thus
\[
 K(t,y)=\E_{t,y}\bigl[
 \ee^{-\beta(\zeta-t)}K(\zeta,Z_\zeta)\mathbf1_{\{\zeta<T\}}\bigr].
\]
The diffusion preserves the sign of $y$ and has positive probability
of hitting a nonzero endpoint before $T$. Hence $K/y>0$.
Continuity across zero follows from
Lemma~\ref{lem:natural-boundary}, proving strict decrease of $-\Vd_y$.
\end{proof}

\subsection{Boundary Curves and the Effect of the Right Slope}
\label{subsec:auxiliary-curves}

For $t<T$ define
\begin{equation}\label{eq:generic-endpoint-curves}
 b_\ell(t):=-\Vd_y(t,1),\qquad b_u(t):=-\Vd_y(t,1-\kappa).
\end{equation}
For $\kappa\ge1$ we also need the state corresponding to zero slope:
\begin{equation}\label{eq:zero-dual-curve}
 b_0(t):=-\Vd_y(t,0)=m\ee^{-\beta(T-t)} .
\end{equation}
Thus $b_u=b_0$ for $\kappa=1$. The role of each curve in the stopping
rule will follow from Theorem~\ref{thm:direct-verification}.

When $0<\kappa<1$, differentiation of \eqref{eq:aux-series} gives
\begin{equation}\label{eq:bl-series}
 \begin{aligned}
 b_\ell(t)&=m+\sum_{n\ge1}(-1)^n\lambda_n B_n(t),\\
 b_u(t)&=m+(1-\kappa)^{-c-1}\sum_{n\ge1}\lambda_n B_n(t).
 \end{aligned}
\end{equation}
For $\kappa\ge1$, put $h=\theta\sqrt{\tau}$ as before. Since
$(c-\lambda)^2=c^2+2\rho/\theta^2$ and
$(c+1)^2-c^2=2\delta/\theta^2$, we have
\[
 \ee^{-\rho\tau}\phi(ch)
 =\ee^{-\beta\tau}\phi((c+1)h)=\phi((c-\lambda)h).
\]
At $r=0$ differentiation of the functions in
Proposition~\ref{prop:half-line} gives
\[
 \begin{aligned}
 \partial_r F_j(\tau,0)
 &=\frac{2}{h}\phi((c+j)h)-2(c+j)\Phi(-(c+j)h),\\
 G_r(\tau,0)
 &=\lambda+2(c-\lambda)\Phi(-(c-\lambda)h)
                    -\frac{2}{h}\phi((c-\lambda)h).
 \end{aligned}
\]
In $u_r(\tau,0)$ the density terms cancel since their common factor
is multiplied by $1-a-(1-a)=0$. Using
$-\Vd_y(t,a)=u_r(\tau,0)/a$ at $a=1$ yields
\begin{equation}\label{eq:bcr}
 b_\ell(t)=2m\bigl[(c+1)\ee^{-\beta\tau}\Phi(-(c+1)h)
                         -c\ee^{-\rho\tau}\Phi(-ch)\bigr].
\end{equation}
For $\kappa>1$ the same calculation at the negative endpoint gives
\begin{equation}\label{eq:bu-sc}
 b_u(t)=b_\ell(t)+\frac{m\kappa}{\kappa-1}
 \bigl[2c\ee^{-\rho\tau}\Phi(-ch)-\lambda
       -2(c-\lambda)\Phi(-(c-\lambda)h)\bigr].
\end{equation}

\begin{proposition}\label{prop:boundary-properties}
The curves are smooth for $t<T$ and tend to $m$ as $t\uparrow T$.
For $t<T$ their ordering is
\[
 \begin{array}{ll}
 0<b_\ell(t)<m<b_u(t),&0<\kappa<1,\\
 0<b_\ell(t)<b_u(t)=b_0(t)\le m,&\kappa=1,\\
 0<b_\ell(t)<b_0(t)\le m<b_u(t),&\kappa>1.
 \end{array}
\]
When $\kappa\ge1$, $b_0(t)=m$ if and only if $\beta=0$.
\end{proposition}
\begin{proof}
The formulas \eqref{eq:bl-series}--\eqref{eq:bu-sc} give smoothness.
The terminal limits follow from \mbox{$\Vd_y(T-,y)=-m$}. The function $H$ in
\eqref{eq:deficit} is positive in the interior and zero at the nonzero
endpoints. Hopf's lemma gives $H_y(\tau,1)<0$ and, for $\kappa\ne1$,
$H_y(\tau,1-\kappa)>0$. Since $-\Vd_y=m+H_y$, the bounds relative to
$m$ follow. Proposition~\ref{prop:aux-mon-conv} and
\eqref{eq:zero-dual-curve} give the remaining inequalities.
\end{proof}

The dependence on the right slope is singular at zero. We display the
parameter $\kappa$ in the notation for the next result.
\begin{proposition}\label{prop:kappa}
Fix $t<T$. For $0<\kappa<1$, $b_\ell(t;\kappa)$ is strictly decreasing
and $b_u(t;\kappa)$ is strictly increasing in $\kappa$. For $\kappa\ge1$,
$b_\ell(t;\kappa)$ is constant, and for $\kappa>1$,
$b_u(t;\kappa)$ is strictly decreasing. Moreover,
\begin{equation}\label{eq:critical-limit}
 \lim_{\kappa\uparrow1} b_u(t;\kappa)
 =\lim_{\kappa\downarrow1} b_u(t;\kappa)=+\infty .
\end{equation}
\end{proposition}
\begin{proof}
For $q=1-\kappa\in(0,1)$ write $H_q$ for the solution of
\eqref{eq:deficit} on $(q,1)$. If $0<q_1<q_2<1$, then
$H_{q_1}-H_{q_2}$ solves the homogeneous equation on $(q_2,1)$,
is positive at $q_2$ for $\tau>0$, and vanishes at $1$.
Comparison and Hopf's lemma give
\[
 b_\ell(t;1-q_1)=m+\partial_y H_{q_1}(\tau,1)
 <m+\partial_y H_{q_2}(\tau,1)=b_\ell(t;1-q_2).
\]

To compare the derivatives at $q_1$ and $q_2$, rescale the left endpoint
to $1$. The function $A_q(\tau,z)=H_q(\tau,qz)/q$ has zero initial and
boundary data and satisfies, for $1<z<1/q$,
\[
 \partial_\tau A_q=\tfrac12\theta^2z^2\partial_{zz}A_q
 +\delta z\partial_z A_q-\rho A_q+m(\rho/q-\beta z).
\]
On $(1,1/q_2)$ the source in the equation for $A_{q_1}-A_{q_2}$ is
$m\rho(1/q_1-1/q_2)>0$. The difference vanishes at $1$ and is positive
at $1/q_2$ for $\tau>0$. Since $\partial_z A_q(\tau,1)=\partial_y H_q(\tau,q)$,
comparison and Hopf's lemma yield
\[
 b_u(t;1-q_1)=m+\partial_z A_{q_1}(\tau,1)
 >m+\partial_z A_{q_2}(\tau,1)=b_u(t;1-q_2).
\]

For $q<1/2$ the source in the equation for $qA_q$ is
$m(\rho-\beta qz)\ge m\delta$ on $(1,2)$. Let $H_*$ solve the same
equation on $(1,2)$ with constant source $m\delta$ and zero initial
and boundary data. Then $qA_q\ge H_*$, with equality at $z=1$.
By Hopf's lemma $\partial_z H_*(\tau,1)>0$, independently of $q$. Hence
\[
 b_u(t;1-q)\ge m+\frac{\partial_z H_*(\tau,1)}{q}
 \longrightarrow+\infty\qquad(q\downarrow0).
\]

Finally, $b_\ell(t)$ in \eqref{eq:bcr} is independent of $\kappa$.
For $\kappa>1$, the bracket in \eqref{eq:bu-sc} is also independent
of $\kappa$ and is positive since $b_u(t)>b_\ell(t)$ by
Proposition~\ref{prop:boundary-properties}. The factor
$\kappa/(\kappa-1)$ is strictly decreasing and tends to infinity as
$\kappa\downarrow1$.
\end{proof}

\section{Value Function and Optimal Strategies}\label{sec:reconstruction}

\subsection{Reconstruction and Regularity}

With $\Vd$ as in Section~\ref{sec:dual}, define
\begin{equation}\label{eq:unified-candidate}
v(t,x):=\min_{1-\kappa\le y\le1}
\{\Vd(t,y)+xy\},
\qquad (t,x)\in[0,T]\times\mathbb R.
\end{equation}
For $t<T$, Proposition~\ref{prop:aux-mon-conv} gives a unique minimizer
$y^*(t,x)$ in \eqref{eq:unified-candidate}. For $b_\ell(t)<x<b_u(t)$,
the minimizer is the unique solution of
\begin{equation}\label{eq:inverse}
 x=-\Vd_y(t,y^*(t,x)).
\end{equation}
By \eqref{eq:generic-endpoint-curves}, the minimizer is $1$ for
$x\le b_\ell(t)$ and $1-\kappa$ for $x\ge b_u(t)$. Hence
\begin{equation}\label{eq:candidate-pieces}
v(t,x)=
\begin{cases}
x, &x\le b_\ell(t),\\[2pt]
\Vd(t,y^*(t,x))+xy^*(t,x),
&b_\ell(t)<x<b_u(t),\\[2pt]
\Vd(t,1-\kappa)+(1-\kappa)x,
&x\ge b_u(t).
\end{cases}
\end{equation}
For $\kappa\ne1$ the last line equals $m\kappa+(1-\kappa)x$.
For $\kappa=1$ it equals $m\ee^{-\rho(T-t)}$. If $\kappa>1$, the
minimizer changes sign at $x=b_0(t)$.

We will use the region where the minimizer is interior and nonzero:
\begin{equation}\label{eq:strict-concavity-set}
 \mathcal D:=\{(t,x)\in[0,T)\times\R:
        1-\kappa<y^*(t,x)<1,\ y^*(t,x)\ne0\}.
\end{equation}
\begin{proposition}\label{prop:reconstruction}
The function $v$ is continuous on $[0,T]\times\R$, with
$v(T,\cdot)=\Psi$. For $t<T$, $v(t,\cdot)$ is concave and continuously
differentiable, its derivative is locally absolutely continuous, and
\begin{equation}\label{eq:candidate-bounds}
 v\le\Psi,\qquad |v_x|\le\max\{1,|1-\kappa|\},\qquad
 |v(t,x)|\le C(1+|x|).
\end{equation}
On $\mathcal D$, $v$ is of class $C^{1,2}$, satisfies $v_{xx}<0$
and solves \eqref{eq:nonlinear} classically. For $t<T$,
\begin{equation}\label{eq:candidate-set}
 \{x:v(t,x)<\Psi(x)\}=
 \begin{cases}
 (b_\ell(t),b_u(t)),&\kappa\ne1,\\
 (b_\ell(t),\infty),&\kappa=1.
 \end{cases}
\end{equation}
\end{proposition}
\begin{proof}
Minimization over the compact interval $[1-\kappa,1]$ gives continuity,
concavity in $x$ and the growth bound. At maturity,
\[
 v(T,x)=\min_{1-\kappa\le y\le1}\{m(1-y)+xy\}
       =\min\{x,m\kappa+(1-\kappa)x\}=\Psi(x).
\]
For $t<T$, evaluating the objective at $1$ and $1-\kappa$ gives
\[
 v(t,x)\le
 \begin{cases}
 \min\{x,m\kappa+(1-\kappa)x\},&\kappa\ne1,\\
 \min\{x,m\ee^{-\rho(T-t)}\},&\kappa=1.
 \end{cases}
\]
Both bounds are at most $\Psi(x)$, and the inequality is strict
whenever the unique minimizer is interior. For $\kappa=1$ and
$x\ge b_0(t)$ we also have
\[
 m\ee^{-\rho(T-t)}<m\ee^{-\beta(T-t)}\le \min\{x,m\}.
\]
Together with \eqref{eq:candidate-pieces} and the ordering of the curves,
this proves \eqref{eq:candidate-set}.

Uniqueness and continuity of the minimizer give the envelope identity
$v_x=y^*$ and the derivative bound in \eqref{eq:candidate-bounds}.
In particular the first derivatives match at $b_\ell$ and $b_u$,
and $v_x(t,b_0(t))=0$ for $\kappa\ge1$.
On $\mathcal D$, applying the implicit function theorem to
\eqref{eq:inverse} gives
\begin{equation}\label{eq:inverse-derivatives}
 v_x=y^*,\qquad v_{xx}=-\frac{1}{\Vd_{yy}(t,y^*)}<0,\qquad
 v_t=\Vd_t(t,y^*).
\end{equation}
Substitution in \eqref{eq:aux-pde} gives \eqref{eq:nonlinear}.

Since $\Vd_{yy}$ is positive up to each nonzero endpoint, $v_{xx}$
can be unbounded only near $b_0(t)$ when $\kappa\ge1$.
In this case put $x_t(y)=-\Vd_y(t,y)$. If $0<d<\varepsilon$ are
small, the substitution $\dd x=-\Vd_{yy}(t,y)\,\dd y$ gives
\[
 \int_{x_t(\varepsilon)}^{x_t(d)}|v_{xx}(t,x)|\,\dd x
 =\int_d^\varepsilon
       \frac{\Vd_{yy}(t,y)}{\Vd_{yy}(t,y)}\,\dd y
 =\varepsilon-d .
\]
Letting $d\downarrow0$ gives
\[
 \int_{x_t(\varepsilon)}^{b_0(t)} |v_{xx}(t,x)|\,\dd x
 =\varepsilon=v_x(t,x_t(\varepsilon))-v_x(t,b_0(t)).
\]
For $\kappa>1$ the same substitution on $(-\varepsilon,0)$ gives
\[
 \int_{b_0(t)}^{x_t(-\varepsilon)} |v_{xx}(t,x)|\,\dd x
 =\varepsilon=v_x(t,b_0(t))-v_x(t,x_t(-\varepsilon)).
\]
For $\kappa=1$, $v_x=0$ to the right of $b_0(t)$. At the other
joining points, $v_{xx}$ is locally bounded on both sides and $v_x$
is continuous. Since $v_{xx}\le0$ wherever it exists, adding the
integral identities gives
$v_x(t,b)-v_x(t,a)=\int_a^b v_{xx}(t,x)\,\dd x$ for all $a<b$.
This proves local absolute continuity.
\end{proof}

\subsection{An Admissible Feedback Control}

On $\mathcal D$ in \eqref{eq:strict-concavity-set}, the maximizing control
in \eqref{eq:HJBI} for $v$ is
\begin{equation}\label{eq:continuation-feedback}
\pi_C(t,x)
:=-\frac{\mu}{\sigma^2}\frac{v_x(t,x)}{v_{xx}(t,x)}
=\frac{\mu}{\sigma^2}y^*(t,x)
\Vd_{yy}(t,y^*(t,x)).
\end{equation}
The controller must secure $v$ even if the stopper waits after the state
reaches a point where $v=\Psi$. We extend $\pi_C$ to the intervals
where $v=\Psi$ by affine functions that match $\pi_C$ at the boundaries
and give nonnegative discounted drift throughout those intervals.
For $t<T$, set
\begin{equation}\label{eq:global-feedback}
\widehat\pi(t,x):=
\begin{cases}
\displaystyle \frac{\delta}{\mu}\bigl(x+b_\ell(t)\bigr),
&x\le b_\ell(t),\\[6pt]
\pi_C(t,x), &(t,x)\in\mathcal D,\\[4pt]
0, &y^*(t,x)=0,\\[4pt]
\displaystyle \frac{\delta}{\mu}\bigl(x+b_u(t)\bigr)
+\frac{2\rho m\kappa}{\mu(1-\kappa)},
&\kappa\ne1,\ x\ge b_u(t).
\end{cases}
\end{equation}
The third case is empty for $0<\kappa<1$. It consists of $x\ge b_0(t)$
for $\kappa=1$ and $x=b_0(t)$ for $\kappa>1$. Set $\widehat\pi(T,x)=0$.

\begin{lemma}\label{lem:feedback-admissible}
For every $(t,x)$ the closed-loop equation for \eqref{eq:global-feedback}
admits a nonexplosive strong solution $\widehat X$ satisfying
\begin{equation}\label{eq:closed-loop-moment}
 \E\left[\sup_{t\le s\le T}|\widehat X_s|^2+
      \int_t^T|\widehat\pi(s,\widehat X_s)|^2\,\dd s\right]
 \le C(1+x^2).
\end{equation}
In particular, the resulting control process belongs to $\mathcal A_t$.
For $\kappa\ge1$ a solution starting off $b_0$ cannot reach it before $T$.
\end{lemma}

\begin{proof}
By \eqref{eq:dual-curvature-bound} and \eqref{eq:continuation-feedback},
\[
 \sup_{\mathcal D}|\pi_C|\le
 \frac{|\mu|}{\sigma^2}\sup_{0\le t<T,\,1-\kappa\le y\le1}|K(t,y)|<\infty .
\]
The curves have finite terminal limits, so the affine extensions in
\eqref{eq:global-feedback} give $|\widehat\pi(t,x)|\le C(1+|x|)$
uniformly in $t$. To check continuity, use \eqref{eq:endpoint}:
\[
 \begin{aligned}
 \lim_{x\downarrow b_\ell(t)}\pi_C(t,x)
 &=\frac{\mu}{\sigma^2}\Vd_{yy}(t,1)
   =\frac{2\delta}{\mu}b_\ell(t),\\
 \lim_{x\uparrow b_u(t)}\pi_C(t,x)
 &=\frac{\mu}{\sigma^2}(1-\kappa)\Vd_{yy}(t,1-\kappa)\\
 &=\frac{2}{\mu}\left[\delta b_u(t)+\frac{\rho m\kappa}{1-\kappa}\right]
 \quad(\kappa\ne1).
 \end{aligned}
\]
These limits agree with the affine extensions. For $\kappa\ge1$,
$\pi_C$ tends to zero at $b_0(t)$ by Lemma~\ref{lem:natural-boundary}.
The feedback control is locally Lipschitz in $x$ before $T$, except possibly
at $b_0(t)$ when $\kappa\ge1$. Indeed, on $\mathcal D$,
\[
 \partial_x\pi_C(t,x)=-\frac{\mu}{\sigma^2}
 \frac{K_y(t,y^*(t,x))}{\Vd_{yy}(t,y^*(t,x))},
\]
and the quotient is locally bounded up to each nonzero endpoint by
parabolic regularity and Proposition~\ref{prop:aux-mon-conv}.
Local existence and pathwise uniqueness therefore hold up to explosion
or, for $\kappa\ge1$, first contact with $b_0$.

For $r<T$ and a given state $X_r$, let $Y$ solve the dual equation
with $\eta:=\mu/\sigma$ (so $\eta^2=\theta^2$):
\begin{equation}\label{eq:closed-loop-dual}
 \dd Y_s=\delta Y_s\,\dd s-\eta Y_s\,\dd W_s,\qquad Y_r=y^*(r,X_r).
\end{equation}
Suppose $(r,X_r)\in\mathcal D$. Then $Y_r\ne0$ and $Y$ preserves
its sign. Up to the first exit of $Y$ from $(1-\kappa,1)$ or time
$T$, whichever comes first, set
\begin{equation}\label{eq:closed-loop-construction}
 X_s=-\Vd_y(s,Y_s),\qquad
 \widehat\pi(s,X_s)=\frac{\mu}{\sigma^2}K(s,Y_s).
\end{equation}
With $w=\Vd_y$ in \eqref{eq:pde-WK}, It\^o's formula gives
\[
 \begin{aligned}
 \dd X_s
 &=-\bigl(w_t+\delta Y_s w_y+\tfrac12\theta^2 Y_s^2 w_{yy}\bigr)
      (s,Y_s)\,\dd s+\eta Y_s w_y(s,Y_s)\,\dd W_s\\
 &=\bigl[\beta X_s+\theta^2 K(s,Y_s)\bigr]\,\dd s
       +\eta K(s,Y_s)\,\dd W_s\\
 &=\bigl[\beta X_s+\mu\widehat\pi(s,X_s)\bigr]\,\dd s
       +\sigma\widehat\pi(s,X_s)\,\dd W_s .
 \end{aligned}
\]
Local pathwise uniqueness therefore identifies \eqref{eq:closed-loop-construction}
with the closed-loop solution until exit.

Suppose $\kappa\ge1$. If a first contact with $b_0$ occurred before
$T$ from a side where
the control is nonzero, path continuity and Proposition~\ref{prop:boundary-properties}
would put the path in $\mathcal D$ on an interval just before contact.
We may take a rational starting time $r$ in that interval. The inverse
relation would give $Y_s\to0$ at contact, whereas
\[
 Y_s=Y_r\exp\bigl((\delta-\eta^2/2)(s-r)-\eta(W_s-W_r)\bigr)
\]
has a nonzero limit there. For $x=b_0(t)$ we select
$X_s=b_0(s)$ and $\widehat\pi_s=0$, since $b_0'=\beta b_0$.
For $\kappa=1$ and $x>b_0(t)$ the zero-control solution satisfies
\[
 X_s=x\ee^{\beta(s-t)},\qquad
 X_s-b_0(s)=\ee^{\beta(s-t)}(x-b_0(t))>0 .
\]

Finally, let $\xi_n$ be the first time $|X_s|\ge n$, capped at
$T-1/n$ for $n$ large enough that $T-1/n>t$. By linear growth and
the Burkholder--Davis--Gundy inequality, for $t\le u\le T$,
\[
 \E\sup_{t\le s\le u\wedge\xi_n}|X_s|^2
 \le C(1+x^2)+C\int_t^u
       \E\sup_{t\le r\le s\wedge\xi_n}|X_r|^2\,\dd s .
\]
Gronwall's lemma gives a bound $C(1+x^2)$ independent of $n$.
Hence $\mathbb P(|X_{\xi_n}|\ge n)\le C(1+x^2)/n^2$, which excludes
explosion. Linear growth and monotone convergence now give
$\E\int_t^T|\widehat\pi(s,X_s)|^2\dd s\le C(1+x^2)$.
The drift is integrable and the stochastic integral has an $L^2$ limit
at $T$, so the solution extends continuously there and satisfies
\eqref{eq:closed-loop-moment}. Once the resulting adapted control process
is fixed, \eqref{eq:state} is linear and has a unique strong solution.
Only the selected solution is needed for a start on $b_0$.
\end{proof}

\subsection{The Saddle Point}

Fix $(t,x)$ with $t<T$. Start the dual diffusion
\eqref{eq:closed-loop-dual} at $Y_t=y^*(t,x)$, the minimizer in
\eqref{eq:unified-candidate}. The stopper waits until $Y$ reaches a
nonzero endpoint of $[1-\kappa,1]$ or until maturity, whichever comes
first:
\begin{equation}\label{eq:exit-strategy}
 \gamma^D[\pi]\equiv\gamma^D:=
 \inf\{s\in[t,T]:Y_s\in\{1-\kappa,1\}\setminus\{0\}\}\wedge T .
\end{equation}
The rule is nonanticipating since the same stopping time is used for
every $\pi$. For $\kappa=1$, stopping before $T$ occurs only when $Y$
reaches $1$. If $y^*(t,x)=0$, then $Y_s=0$ for $t\le s\le T$ and
$\gamma^D=T$.

\begin{theorem}[Direct verification]\label{thm:direct-verification}
Under Assumption~1, let $\gamma^D$ be given by \eqref{eq:exit-strategy}
and let $\widehat X$ be the solution selected in
Lemma~\ref{lem:feedback-admissible}, with
$\widehat\pi_s=\widehat\pi(s,\widehat X_s)$. For every
$\pi\in\mathcal A_t$ and $\tau\in\mathcal T_{t,T}$,
\begin{equation}\label{eq:saddle-inequalities}
 J(t,x;\pi,\gamma^D)\le v(t,x)
 =J(t,x;\widehat\pi,\gamma^D)\le J(t,x;\widehat\pi,\tau).
\end{equation}
Thus $U^-=U^+=V=v$ and $(\widehat\pi,\gamma^D)$ is a saddle point.
The continuation region is given by \eqref{eq:candidate-set} with $V=v$.
Under $\widehat\pi$,
\begin{equation}\label{eq:exit-identity}
 \gamma^D=\inf\{s\in[t,T]:V(s,\widehat X_s)=\Psi(\widehat X_s)\}
 \quad\text{almost surely}.
\end{equation}
\end{theorem}

\begin{proof}
\emph{The stopper's bound.}
Fix $\pi\in\mathcal A_t$. If $y^*(t,x)=0$, then $\kappa\ge1$ and
$\Psi\le m$, whence $J(t,x;\pi,T)\le m\ee^{-\rho(T-t)}=v(t,x)$.
Otherwise, up to $\gamma^D$ set
\[
 M_s=\ee^{-\rho(s-t)}
        \bigl[\Vd(s,Y_s)+X^\pi_s Y_s\bigr].
\]
By \eqref{eq:state} and \eqref{eq:closed-loop-dual},
\[
 \dd\langle X^\pi,Y\rangle_s
   =-\sigma\eta\pi_s Y_s\,\dd s=-\mu\pi_s Y_s\,\dd s .
\]
Thus the product rule and It\^o's formula give, for $s<\gamma^D$,
\begin{align*}
 \dd(X_s^\pi Y_s)
 &=[(\beta+\delta)X_s^\pi+(\mu-\sigma\eta)\pi_s]Y_s\,\dd s\\
 &\quad+Y_s(\sigma\pi_s-\eta X_s^\pi)\,\dd W_s\\
 &=\rho X_s^\pi Y_s\,\dd s
     +Y_s(\sigma\pi_s-\eta X_s^\pi)\,\dd W_s,\\
 \dd\Vd(s,Y_s)
 &=\bigl[\Vd_t+\delta y\Vd_y+\tfrac12\theta^2 y^2\Vd_{yy}\bigr]
       (s,Y_s)\,\dd s\\
 &\quad-\eta Y_s\Vd_y(s,Y_s)\,\dd W_s\\
 &=\rho\Vd(s,Y_s)\,\dd s
     -\eta Y_s\Vd_y(s,Y_s)\,\dd W_s .
\end{align*}
The last equality follows from \eqref{eq:aux-pde}. Discounting cancels
both drift terms:
\begin{equation}\label{eq:verification-martingale}
 \dd M_s=\ee^{-\rho(s-t)}Y_s
 \bigl[\sigma\pi_s-\eta\bigl(X^\pi_s+\Vd_y(s,Y_s)\bigr)\bigr]
 \,\dd W_s.
\end{equation}
We first apply these formulas before $T$, stopping $Y$ on exit from
compact subintervals of $(1-\kappa,1)\setminus\{0\}$. Since $Y$
preserves its sign and stays in $[1-\kappa,1]$ up to $\gamma^D$,
\eqref{eq:dual-curvature-bound}, \eqref{eq:state-moment}
and admissibility give
\[
 \begin{aligned}
 &\E\int_t^{\gamma^D}|Y_s|^2
     \bigl|\sigma\pi_s-\eta\bigl(X_s^\pi+\Vd_y(s,Y_s)\bigr)\bigr|^2
      \,\dd s\\
 &\qquad\le C\,\E\int_t^T(1+|\pi_s|^2+|X_s^\pi|^2)\,\dd s<\infty .
 \end{aligned}
\]
The stochastic integral therefore converges in $L^2$ as the stopping
times increase to $\gamma^D$. By continuity, $M$ stopped at $\gamma^D$
is a true martingale. If $\gamma^D=t$, the assertion is immediate.

At $s=\gamma^D$, either $s=T$ or $Y_s$ is a nonzero endpoint of
$[1-\kappa,1]$. In either case, \eqref{eq:aux-terminal} gives
\[
 \Vd(s,Y_s)+zY_s
 =m(1-Y_s)+zY_s
 \ge \min_{1-\kappa\le y\le1}\{m(1-y)+zy\}=\Psi(z).
\]
With $z=X^\pi_{\gamma^D}$, optional sampling yields
\[
 J(t,x;\pi,\gamma^D)\le\E M_{\gamma^D}=M_t=v(t,x).
\]

\medskip
\noindent\emph{The controller's bound.}
On $\mathcal D$, \eqref{eq:nonlinear} gives
\[
 \mathfrak D^p v
 =\frac{\theta^2v_x^2}{2v_{xx}}+\mu p v_x+\tfrac12\sigma^2 p^2 v_{xx}
 =\tfrac12\sigma^2v_{xx}(p-\pi_C)^2 .
\]
Thus $\mathfrak D^{\widehat\pi}v=0$ on $\mathcal D$. On the affine
parts where $v=\Psi$, substitution in \eqref{eq:controlled-generator} gives
\begin{equation}\label{eq:global-generator-sign}
 \mathfrak D^{\widehat\pi}v(s,z)=
 \begin{cases}
 \delta b_\ell(s),&z<b_\ell(s),\\
 \delta(1-\kappa)b_u(s)+\rho m\kappa,&
          \kappa\ne1,\ z>b_u(s).
 \end{cases}
\end{equation}
By \eqref{eq:endpoint} and Proposition~\ref{prop:aux-mon-conv},
\[
 \begin{aligned}
 \delta b_\ell(s)&=\tfrac12\theta^2\Vd_{yy}(s,1)>0,\\
 \delta(1-\kappa)b_u(s)+\rho m\kappa
   &=\tfrac12\theta^2(1-\kappa)^2\Vd_{yy}(s,1-\kappa)>0
       \quad(\kappa\ne1).
 \end{aligned}
\]
For $\kappa=1$ and $z>b_0(s)$, $v(s,z)=m\ee^{-\rho(T-s)}$ and
$\widehat\pi(s,z)=0$, so the discounted drift is zero.

Suppose first that $y^*(t,x)\ne0$. Localize $\tau$ before $T$, at
large levels of $|\widehat X|$ and, for $\kappa\ge1$, away from $b_0$.
The resulting stopping times $\tau_n$ increase to $\tau$ almost surely
by Lemma~\ref{lem:feedback-admissible}. On each localized region $v$
is $C^{1,2}$ up to the two sides of $b_\ell$ and, for $\kappa\ne1$,
$b_u$. The curves are smooth and disjoint. The change-of-variable
formula with local time on curves \cite{Peskir2005} gives
\begin{align*}
 \ee^{-\rho(\tau_n-t)}v(\tau_n,\widehat X_{\tau_n})
 &=v(t,x)+\int_t^{\tau_n}\ee^{-\rho(s-t)}
             \mathfrak D^{\widehat\pi_s}v(s,\widehat X_s)\,\dd s\\
 &\quad+\int_t^{\tau_n}\ee^{-\rho(s-t)}
             \sigma\widehat\pi_s v_x(s,\widehat X_s)\,\dd W_s\\
 &\quad+\tfrac12\sum_b\int_t^{\tau_n}\ee^{-\rho(s-t)}
          [v_x]_b(s)\,\dd L_s^0(\widehat X-b).
\end{align*}
The sum runs over $b_\ell$ and, if $\kappa\ne1$, $b_u$. For each such
curve $b$, smooth fit gives
\[
 [v_x]_b(s):=v_x(s,b(s)+)-v_x(s,b(s)-)=0,
\]
so the local time terms vanish. Since $b$ has finite variation up to
$\tau_n$, the occupation density formula gives
\[
 \int_t^{\tau_n}\mathbf1_{\{\widehat X_s=b(s)\}}
       \sigma^2\widehat\pi_s^2\,\dd s
 =\int_t^{\tau_n}\mathbf1_{\{\widehat X_s-b(s)=0\}}\,
        \dd\langle\widehat X-b\rangle_s=0 .
\]
The feedback control is nonzero on each of these curves by \eqref{eq:endpoint}
and Lemma~\ref{lem:feedback-admissible}. Thus $\widehat X$ spends zero
Lebesgue time on the curves, and the drift is nonnegative almost everywhere.

The stochastic integral has zero expectation by
\eqref{eq:candidate-bounds} and \eqref{eq:closed-loop-moment}. Hence
\[
 v(t,x)\le\E\bigl[\ee^{-\rho(\tau_n-t)}
                  v(\tau_n,\widehat X_{\tau_n})\bigr].
\]
The same estimates bound the discounted values by the integrable
random variable $C(1+\sup_{t\le s\le T}|\widehat X_s|)$. Dominated
convergence and $v\le\Psi$ give
\[
 v(t,x)\le \E\bigl[\ee^{-\rho(\tau-t)}v(\tau,\widehat X_\tau)\bigr]
             \le J(t,x;\widehat\pi,\tau).
\]
If $y^*(t,x)=0$, the selected zero-control path satisfies
$\ee^{-\rho(s-t)}v(s,\widehat X_s)=m\ee^{-\rho(T-t)}$ for all $s$,
giving the same bound.

\medskip
\noindent\emph{Equality and the exit time.}
The bounds imply $U^+\le v\le U^-$. Together with $U^-\le U^+$,
they prove equality of the value functions. Choosing $\pi=\widehat\pi$
and $\tau=\gamma^D$ gives \eqref{eq:saddle-inequalities}.
If $y^*(t,x)$ is a nonzero endpoint of $[1-\kappa,1]$, both times
in \eqref{eq:exit-identity} equal $t$. If $y^*(t,x)=0$, then
$v(s,\widehat X_s)<\Psi(\widehat X_s)$ for all $s<T$ along the selected
path. Otherwise, \eqref{eq:closed-loop-construction} gives
$\widehat X_s=-\Vd_y(s,Y_s)$ for $t\le s<\gamma^D$. Thus
$b_\ell(s)<\widehat X_s<b_u(s)$ before $\gamma^D$. If $\gamma^D<T$,
continuity and \eqref{eq:generic-endpoint-curves} place $\widehat X$
at the corresponding stopping boundary at $\gamma^D$. Since $v(T,\cdot)=\Psi$,
\eqref{eq:candidate-set} gives \eqref{eq:exit-identity} in all cases.
\end{proof}

Thus $b_\ell$ is always a stopping boundary, and $b_u$ is a stopping
boundary precisely when $\kappa\ne1$. At $\kappa=1$ the finite curve
$b_u=b_0$ marks the start of the region of zero control. For $\kappa>1$
the optimal control changes sign at $b_0$ inside the continuation region.

\section{Numerical Results and Comparative Statics}\label{sec:numerics}

We take $m=T=\sigma=1$, $\mu=\theta=0.5$, $\beta=0.02$ and $\rho=0.05$
unless otherwise indicated. Each figure shows $\kappa=0.5,1,1.5$ from
left to right. In the figures, the superscripts $\mathrm{nd}$,
$\mathrm{cr}$ and $\mathrm{sc}$ refer to these three cases.
In particular, $b^{\mathrm{cr}}=b_\ell$ and
$\widehat b^{\mathrm{cr}}=b_0$ for $\kappa=1$.
Table~\ref{tab:kappa} illustrates Proposition~\ref{prop:kappa} at
$t=T/2$. As $\kappa$ approaches one, the upper stopping boundary moves
far above the benchmark. At $\kappa=1$ the threshold $b_0$ lies below
the benchmark and there is no upper stopping boundary.

\begin{table}[htbp]
 \caption{Stopping boundaries and the state of zero dual slope at $t=T/2$.
 A dash means that the corresponding curve does not exist}
 \label{tab:kappa}
 \centering
 \begin{tabular}{crrr}
 \toprule
 $\kappa$ & Lower boundary & Upper boundary & $b_0$\\
 \midrule
 $0.50$ & $0.92297$ & $1.14942$ & ---\\
 $0.75$ & $0.91756$ & $1.35991$ & ---\\
 $0.95$ & $0.91755$ & $3.00562$ & ---\\
 $1.00$ & $0.91755$ & ---       & $0.99005$\\
 $1.05$ & $0.91755$ & $3.47159$ & $0.99005$\\
 $1.50$ & $0.91755$ & $1.28242$ & $0.99005$\\
 $2.00$ & $0.91755$ & $1.16080$ & $0.99005$\\
 \bottomrule
 \end{tabular}
\end{table}

For $\kappa<1$ let $s_N$ denote either sum in \eqref{eq:bl-series},
including the constant and prefactor, truncated at $N$ terms.
The leading truncation error is proportional to $1/N$ by \eqref{eq:qn}.
For Table~\ref{tab:kappa} we used $2s_{2N}-s_N$ with $N=300{,}000$.
Doubling $N$ from $150{,}000$ changed both estimates by less than
$3.2\times10^{-11}$ in all three cases. The other entries follow
directly from \eqref{eq:zero-dual-curve}, \eqref{eq:bcr} and
\eqref{eq:bu-sc}.

\subsection{The Value Function, Control and Boundaries}

\begin{figure}[htbp]
 \centering
 \includegraphics[width=\linewidth]{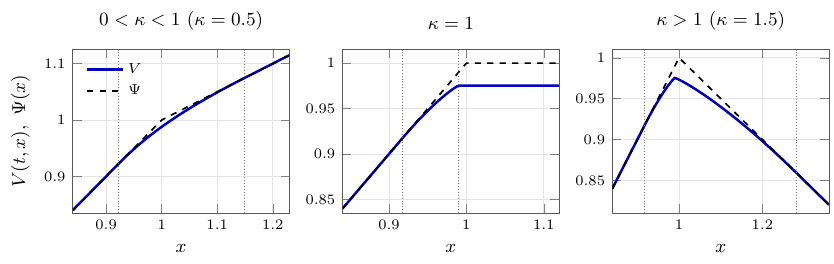}
 \caption{Value function (solid) and payoff (dashed) at $t=T/2$}
 \label{fig:value}
\end{figure}

\begin{figure}[htbp]
 \centering
 \includegraphics[width=\linewidth]{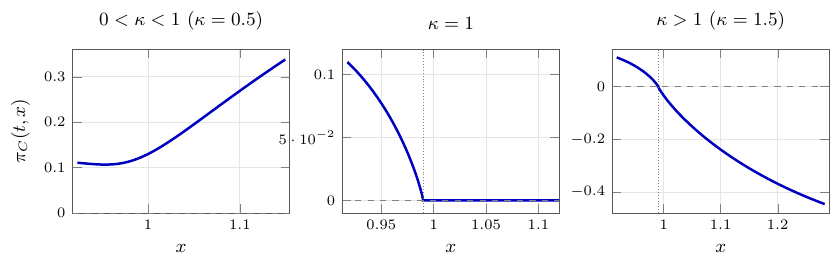}
 \caption{Optimal feedback control in the continuation region at $t=T/2$.
 The affine extensions in the stopping region are omitted}
 \label{fig:control}
\end{figure}

Figures~\ref{fig:value} and~\ref{fig:control} show the value function and
optimal control at $t=T/2$. We use $y$ as a parameter and plot
the value function and control against $x=-\Vd_y(t,y)$ using the formulas
from \eqref{eq:unified-candidate} and \eqref{eq:continuation-feedback}.
For $\kappa=1$, both the value function and the control are constant
to the right of $b_0(t)$, with respective values $0.97531$ and zero.
For $\kappa=1.5$ the control changes sign at the same state.


For $\kappa=0.5$ we compute $K$ from
$y^{c+1}K=-w_{zz}+(2c+1)w_z-c(c+1)w$,
using the exact sum in the proof of Proposition~\ref{prop:aux-series}
for the leading terms of $-w_{zz}$ and \eqref{eq:endpoint} at the
endpoints. On a uniform grid of $1{,}400$ points in
$[-L+2\times10^{-5},-2\times10^{-5}]$ for $\log y$, increasing the
truncation from $3{,}000$ to $6{,}000$ terms changed $x$, $v$ and
$\widehat\pi$ by at most $1.4\times10^{-5}$, $7.0\times10^{-6}$
and $1.7\times10^{-6}$, respectively. For $\kappa\ge1$ we used
\eqref{eq:halfline} on $0\le r\le8$ with step $1/300$ and added the
limits at $y=0$.

\begin{figure}[htbp]
 \centering
 \includegraphics[width=\linewidth]{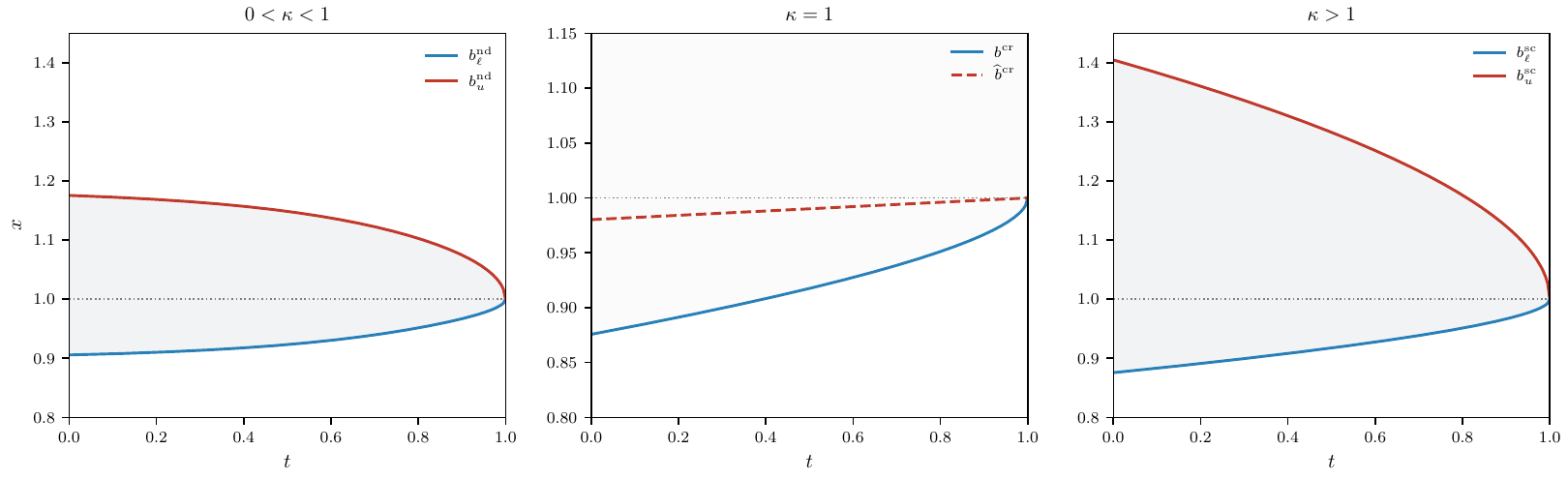}
 \caption{Stopping boundaries (solid) and the threshold $b_0$ for zero
 control when $\kappa=1$ (dashed)}
 \label{fig:boundaries}
\end{figure}

Figure~\ref{fig:boundaries} shows why the stopper may act at either end
of the continuation interval. At a low state, waiting lets the controller
push the state upward and increase the payment. The lower boundary
therefore acts as a \emph{profit-taking boundary} for the minimizing
stopper. For $\kappa<1$, the payoff still increases above $m$ and the
upper boundary limits further losses. It is a \emph{stop-loss boundary}.
For $\kappa>1$ the controller instead pushes high states back toward $m$.
The stopper can lock in the current low payment before this reversal,
so the upper boundary also serves to take profits. For $\kappa=1$ the
cap removes this incentive to stop at high states. Compared with the
usual one-sided exercise rule for an American put, the game allows both
a second exercise boundary and a change in control without exercise.

\subsection{Sensitivity to Model Parameters}

\begin{figure}[htbp]
 \centering
 \includegraphics[width=\linewidth]{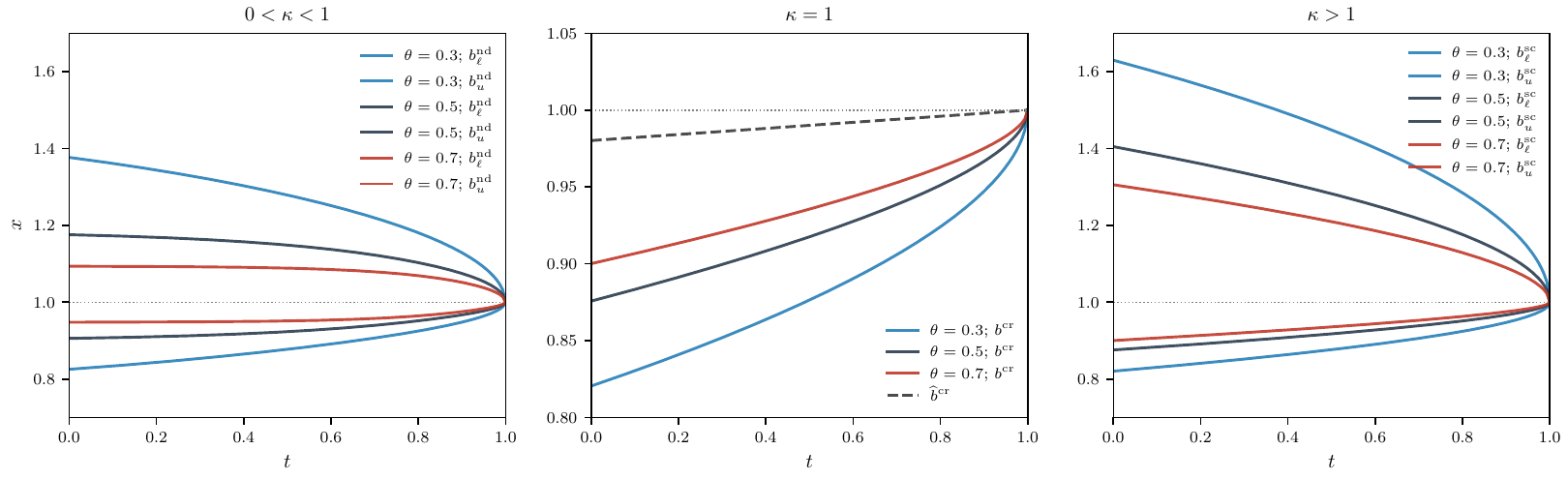}
 \caption{Effect of the drift-to-volatility ratio $\theta=0.3,0.5,0.7$}
 \label{fig:theta}
\end{figure}

\begin{figure}[htbp]
 \centering
 \includegraphics[width=\linewidth]{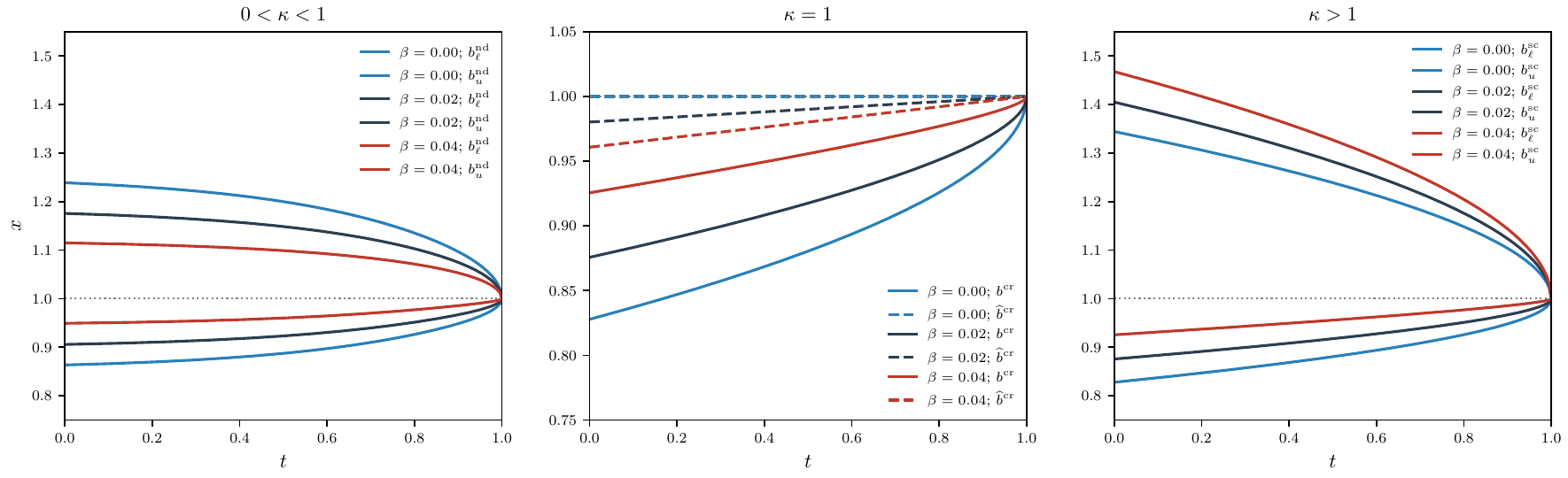}
 \caption{Effect of the autonomous drift $\beta=0,0.02,0.04$}
 \label{fig:beta}
\end{figure}

\begin{figure}[htbp]
 \centering
 \includegraphics[width=\linewidth]{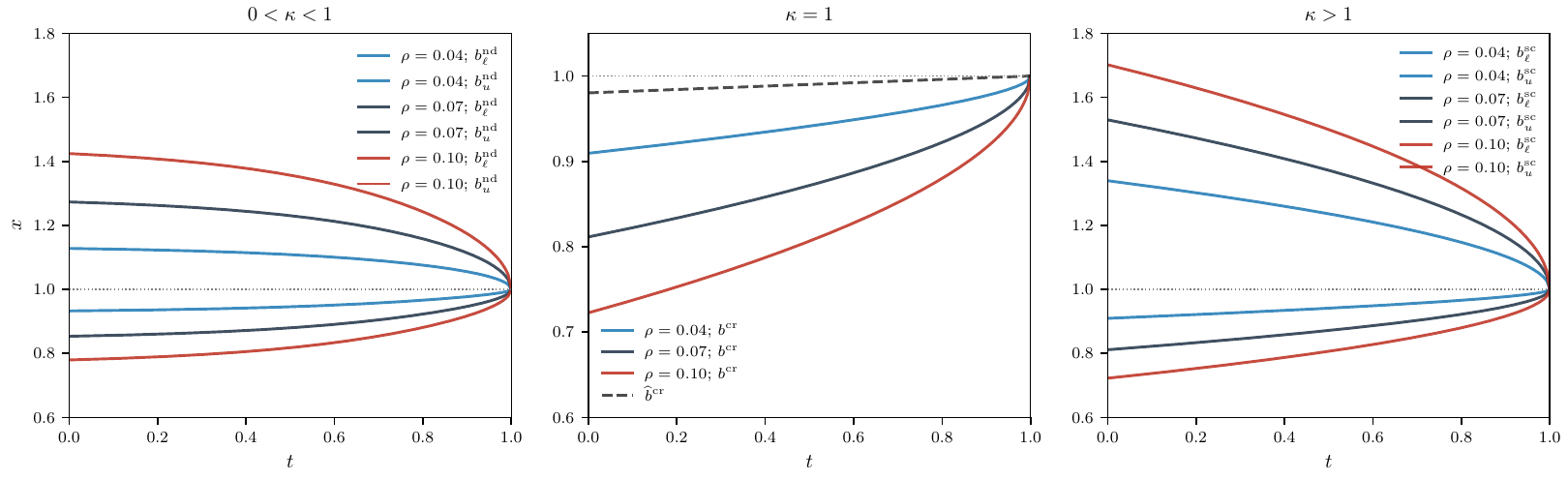}
 \caption{Effect of the discount rate $\rho=0.04,0.07,0.10$}
 \label{fig:rho}
\end{figure}

Figures~\ref{fig:theta}--\ref{fig:rho} vary one parameter at a time.
The following comparisons apply to the parameter ranges shown.


Increasing $\theta$ raises the lower stopping boundary and lowers the
upper stopping boundary whenever it exists. A larger discount rate
$\rho$ moves the same boundaries in the opposite directions. Neither
parameter affects $b_0$. Increasing $\beta$ raises the lower boundary
in all three cases. For $\kappa=0.5$ the upper boundary falls, whereas
for $\kappa=1.5$ it rises. In the critical case $b_0$ falls, shortening
the interval on which the controller acts.

\FloatBarrier
\section{Conclusions}\label{sec:conclusions}

The two slopes of the payoff determine a fixed interval on which a
linear equation yields the stopping boundaries and the optimal control.
A zero right slope changes the nature of the optimal decision. The
upper stopping boundary recedes to infinity as the slope tends to zero,
while at zero slope a finite threshold marks the onset of zero control.
Extending the feedback control to the stopping region allows the
controller to secure the game value against every stopping time.

\section*{Acknowledgements}
This work was supported in part by the National Natural Science Foundation
of China under Grants 12271274 and 12571514.

\section*{Declarations}
\noindent\textbf{Funding} National Natural Science Foundation of China,
Grants 12271274 and 12571514.

\smallskip
\noindent\textbf{Competing Interests} The authors have no competing
interests to declare.

\smallskip
\noindent\textbf{Data Availability} The numerical examples use no
external datasets. The formulas, parameter values and numerical procedure
for reproducing the table and figures are given in
Sections~\ref{sec:dual}--\ref{sec:numerics}.

\smallskip
\noindent\textbf{Author Contributions} Lihua Bai secured funding, supervised the
research and revised the manuscript. Linyu Miao formulated the problem,
developed the method, proved the results, carried out the computations,
prepared the figures and table, and wrote the first draft.

\smallskip
\noindent\textbf{Use of Artificial Intelligence} The authors used OpenAI
Codex (GPT-5) to assist with the detailed calculations involved in solving
the auxiliary equations by Fourier series and heat kernels and to polish
the English. The authors take full responsibility for the manuscript.

\begingroup
\interlinepenalty=10000

\endgroup
\end{document}